\documentclass[11pt,letterpaper]{article}

\usepackage[margin=1.1in]{geometry}
\usepackage{amsmath,amssymb}
\usepackage{booktabs}
\usepackage{graphicx}
\usepackage{tikz}
\usepackage{natbib}
\usepackage{enumitem}
\usepackage{microtype}
\usepackage{caption}

\usetikzlibrary{arrows.meta,positioning}

\title{\scshape Linking Professional Development to Classroom Practices: A SEM Analysis of Teachers' Beliefs and Professional Learning Communities as Parallel Mediators}

\author{\scshape Mengting Sun$^{1}$ \and \scshape Changjian Xie$^{2,*}$}

\date{}

\begin{document}

\maketitle

\begin{center}
\small
$^{1}$ Suzhou High-tech Zone Experimental Junior High School, Suzhou, 215000, China\\
$^{2}$ Xi'an Jiaotong-Liverpool University, Suzhou, 215123, China\\
$^{*}$ Corresponding author: Changjian.Xie@xjtlu.edu.cn (C. Xie); first author: 2531913448@qq.com (M. Sun)
\end{center}

\begin{abstract}
\noindent This study examines how teachers' professional development (PD) is associated with their self-reported mathematics teaching practices, and whether teachers' mathematics teaching beliefs (MTB) and professional learning communities (PLC) carry parallel mediating roles in this association. Drawing on the PISA 2022 teacher questionnaire, we analysed responses from 11{,}065 mathematics teachers across participating educational systems. A partial least squares structural equation model (PLS-SEM) was specified with PD as the exogenous construct, MTB and PLC as parallel mediators, and teaching practices as the outcome. The measurement scales reached acceptable reliability and convergent and discriminant validity. PD was positively associated with teaching practices, and both MTB and PLC were positively associated with practices. Two partial indirect pathways were identified: PD $\rightarrow$ MTB $\rightarrow$ MTP ($\beta=0.073$) and PD $\rightarrow$ PLC $\rightarrow$ MTP ($\beta=0.020$). The explained variance was moderate for practices ($R^2=0.270$) but low for MTB ($R^2=0.047$) and PLC ($R^2=0.012$). Because the data are cross-sectional and self-reported, the results are interpreted as associations consistent with the proposed pathways rather than as evidence of causal effects. The study closes by discussing the limits of PISA-based operationalisation, unmeasured confounders, and the need for cross-system invariance checks and longitudinal designs.

\end{abstract}

\section{Introduction}

Classroom learning outcomes are closely tied to what teachers do in instruction, and teaching practice is therefore a central lever for educational improvement \citep{Wang1993}. Through professional development (PD), teachers are expected to refine their practice, yet evaluations often report only modest or short-lived changes \citep{Lee2023}. A persistent difficulty is the gap between university-based preparation and the realities of classroom teaching, and between subject-matter knowledge and its enactment in instruction \citep{Kaiser2017,Krainer2010}. Whether PD translates into sustained change in practice depends on what teachers bring to that process and on the support structures in which they work.

Teachers' enactment of particular pedagogies is shaped not only by subject-matter knowledge but also by their beliefs about teaching and learning \citep{Ball2001,Remillard2005,Thompson1992}. Practice change typically requires shifts in knowledge, commitment, and affective disposition, together with support from school leadership and colleagues \citep{Clarke2002,Golding2017}. Professional learning communities (PLC) are one organised form of such collegial support: collaborative platforms in which educators share practice, inquire collectively, and work on instructional improvement \citep{Wong2010,Yoo2023}.

Prior work suggests that PD can relate to practice partly through teachers' beliefs, a pathway that has received empirical attention \citep{Berlin2021,Carney2016,Fishman2003}. As a form of collective participation, PLCs also extend what teachers take away from formal PD and build the trust that supports collaborative problem solving \citep{Desimone2002,Garet2001,Little1993}. Two gaps remain, however. First, few quantitative studies have examined how PD relates to classroom practice while jointly considering individual-cognitive and social-organisational mediators. Second, the two pathways---PD $\rightarrow$ beliefs $\rightarrow$ practice and PD $\rightarrow$ PLC $\rightarrow$ practice---have rarely been modelled as parallel mediators in a single framework.

The present study addresses these gaps with a dual-mediation model. PLC is positioned as a mediator at the social-organisational level, and mathematics teaching beliefs as a mediator at the individual cognitive level. The model is grounded in situated and social-cognitive perspectives: learning and practice are socially distributed, while teachers' self-efficacy and value identification mediate how external opportunities reach classroom behaviour. Two research questions guide the analysis:

\begin{enumerate}[label=RQ\arabic*.,leftmargin=*]
\item Is PD associated with teachers' mathematics teaching practices?
\item To what extent do mathematics teaching beliefs and PLC mediate the association between PD and teaching practices?
\end{enumerate}

The authors are based at institutions in mainland China; the analysed sample, however, is the cross-national PISA 2022 teacher sample, and no single national system is treated as the study's primary focus.

\section{Theoretical framework and hypotheses}

\subsection{Professional development}

Teacher PD is now recognised as a core policy instrument for improving instructional quality \citep{Ingvarson2005}. In the literature it spans teachers' own school experiences, pre-service preparation, and in-service practice, and it is commonly described in terms of content focus, active learning, coherence, and sustained duration \citep{Desimone2009,Garet2001,Zaslavsky2003}. Effective mathematics PD tends to embed content knowledge within pedagogical problem solving, giving teachers opportunities to solve tasks, reflect on their reasoning, and adapt tasks for their own classrooms \citep{Lee2023,Zaslavsky2003}.

A boundary of the present study is that PD is operationalised through four PISA items on the extent to which teachers' formal education or training covered mathematics pedagogy, remedial mathematics, special education, and assessment methods. These indicators capture preparation-related opportunities rather than the full range of in-service PD formats, such as workshops, coaching, or lesson study. The construct should therefore be read as a PISA-based proxy for PD-related learning opportunities, not as a comprehensive measure of teacher growth.

\subsection{Professional learning community}

A PLC is a collaborative group of educators who work collectively to examine and improve their practice, with the aim of strengthening student learning \citep{Hord2014}. In the educational literature, PLCs emphasise collective professional learning within cohesive groups rather than individual development alone, and they create structured spaces for intentional, systematic reflection on instruction \citep{Stoll2008,Chauraya2017}.

The PLC construct overlaps with, but should be distinguished from, other established models of teacher collaboration. Communities of practice (CoP), following situated learning theory, frame learning as legitimate peripheral participation in an ongoing community of practice \citep{Lave1991,Wenger1998}. Lesson study, as developed in Japanese practice and adapted internationally, organises teachers around cycles of planning, observing, and refining research lessons \citep{Lewis2002}. Collaborative research likewise pairs researchers and teachers in joint inquiry into classroom problems \citep{Desgagne1997,Jaworski2003}. The PLC measured here is closer to a general collegial-exchange configuration: the PISA items cover exchanging materials, discussing student development, aligning evaluation standards, and attending team conferences. It does not capture the full inquiry cycle of lesson study or the joint research design of CoP-based collaborative research, and these narrower traditions are not subsumed under our PLC measure.

The direction of the PD--PLC relationship warrants clarification. In parts of the literature, PLCs are treated as a context that generates and sustains ongoing PD; conversely, in our model PD precedes PLC engagement in the sense that formal PD supplies ideas and resources that colleagues subsequently exchange in school-based collaboration. The arrow PD $\rightarrow$ PLC in the model reflects this hypothesised sequencing of associations. Because the data are cross-sectional, it should not be read as a causal claim about which construct precedes the other in time.

\subsection{Teachers' beliefs and teaching practices}

Teacher beliefs are understood as personal convictions that filter how teachers perceive situations, set objectives, and act in the classroom \citep{Richardson1996,Pajares1992}. Beliefs about teaching and learning carry weight in instructional decision making \citep{Calderhead1996}, and studies consistently report correspondences between pedagogical beliefs and classroom practice \citep{Fang1996,Thompson1992,Peterson1989,Stipek2001}. Teachers holding inquiry-oriented beliefs tend to emphasise problem solving and student reasoning, whereas teachers with more traditional orientations devote more time to direct instruction of procedures \citep{Peterson1989,Stipek2001}. PD can shift these orientations when it engages teachers in task-based reflection; for example, task-based design research has documented movement from transmission or discovery orientations toward connectionist views of mathematics teaching \citep{Swan2007,Carney2016}.

Mathematics teaching practice is itself a broad and contested term \citep{Charalambous2019,Franke2007}. In this study it is operationalised through nine PISA items that foreground real-life applications, mathematical thinking, understanding of the number system, and connections among mathematical ideas. This is a relatively narrow slice of the full range of classroom practice, and the imbalance in breadth across constructs is acknowledged as a limitation below.

\subsection{Model and hypotheses}

Integrating these perspectives, the model treats PD as the exogenous construct, MTB and PLC as parallel mediators, and MTP as the outcome. The belief pathway rests on the idea that PD reaches practice partly by reshaping teachers' convictions and value identification; the community pathway rests on the idea that PD reaches practice partly through collegial exchange and collective sense making. The following hypotheses are examined:

\begin{itemize}[leftmargin=*]
\item H1: PD is positively associated with teaching practices.
\item H2: PLC is positively associated with teaching practices.
\item H3: PLC mediates the association between PD and teaching practices.
\item H4: Mathematics teaching belief is positively associated with teaching practices.
\item H5: Mathematics teaching belief mediates the association between PD and teaching practices.
\end{itemize}

\begin{figure}[ht]
\centering
\includegraphics[width=0.92\textwidth]{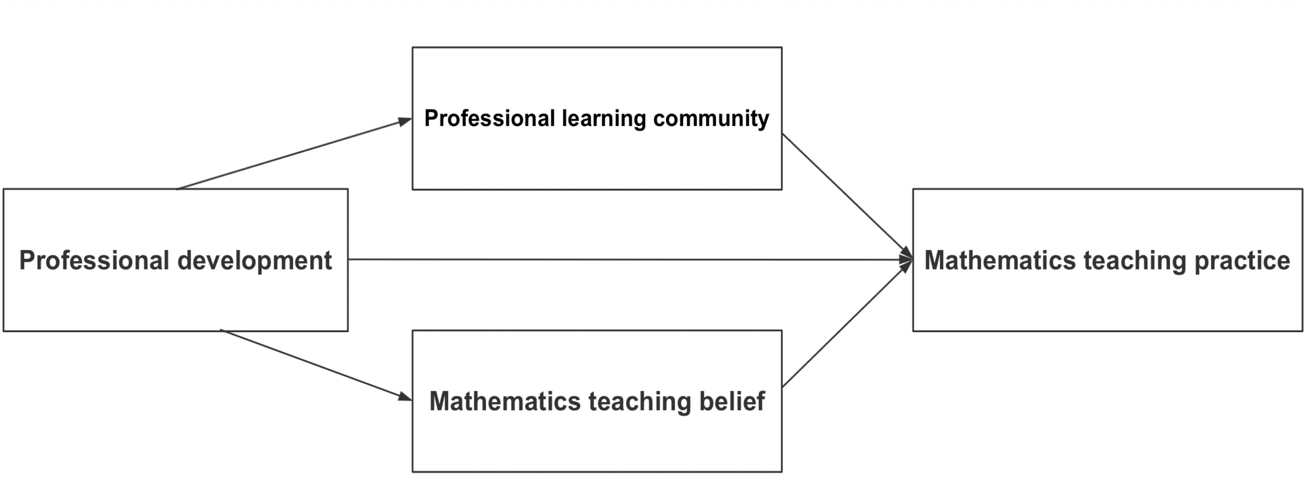}
\caption{Proposed parallel-mediation model. PD = professional development; MTB = mathematics teaching belief; PLC = professional learning community; MTP = mathematics teaching practice. Arrows denote hypothesised associations, not causal effects.}
\label{fig:model}
\end{figure}

\section{Method}

\subsection{Research design and data}

The study uses a quantitative, cross-sectional design \citep{Creswell2002} and draws on the 2022 cycle of the Programme for International Student Assessment (PISA), administered by the OECD. PISA primarily assesses 15-year-olds' application of reading, mathematics, and science to real-world problems, and its teacher questionnaire collects information on teacher backgrounds, PD, instructional practices, pedagogical beliefs, and collaboration. We use the mathematics teacher sample because the constructs are framed around mathematics instruction.

Two features of the data shape the interpretation. First, PISA instruments were designed for cross-national comparison, so items are chosen to capture broadly comparable dimensions across systems; their theoretical coherence within any single study is not guaranteed. Second, practices and beliefs are recorded through teachers' own reports rather than classroom observation, so responses carry self-report bias and possible cross-national differences in how questionnaire items are interpreted.

\subsection{Sample}

Cases were retained only when responses were complete for the PD, PLC, MTB, MTP, and background modules. After listwise deletion of missing responses, the analytic sample comprised 11{,}065 mathematics teachers. Table~\ref{tab:sample} reports the sample characteristics. The average age was 43.45 years ($SD=10.96$); 52.95\% were female and 47.05\% male; 74.92\% held permanent contracts. The sample was nearly evenly split between OECD and non-OECD participating systems.

\begin{table}[h]
\centering
\caption{Sample characteristics ($N=11{,}065$).}
\label{tab:sample}
\begin{tabular}{lcccc}
\toprule
Variable & $n$ & \% & Mean & $SD$ \\
\midrule
Age & 11{,}065 & -- & 43.45 & 10.96 \\
Female & 5{,}859 & 52.95 & -- & -- \\
Male & 5{,}206 & 47.05 & -- & -- \\
Permanent contract & 8{,}290 & 74.92 & -- & -- \\
Fixed-term contract & 2{,}775 & 25.08 & -- & -- \\
OECD system & 5{,}821 & 52.61 & -- & -- \\
Non-OECD system & 5{,}244 & 47.39 & -- & -- \\
\bottomrule
\end{tabular}
\end{table}

\begin{figure}[ht]
\centering
\begin{tikzpicture}[
  box/.style={draw, rounded corners=2pt, align=center, font=\small, minimum width=4.4cm, minimum height=0.85cm},
  excl/.style={draw, rounded corners=2pt, align=left, font=\footnotesize, minimum width=5.2cm, inner sep=6pt},
  arr/.style={-{Stealth[length=2mm]}, thick, gray!70!black}
]
\node[box] (total) {Total mathematics teachers in PISA 2022\\ ($N=15{,}612$)};
\node[box, below=1.6cm of total] (incl) {Participants included in the study\\ ($N=11{,}065$)};
\draw[arr] (total) -- (incl);
\node[excl, right=2.4cm of total] (excl) {
Excluded: incomplete PD module ($N=3{,}763$)\\
Excluded: incomplete PLC module ($N=99$)\\
Excluded: incomplete MTB module ($N=183$)\\
Excluded: incomplete backgrounds ($N=331$)\\
Excluded: incomplete MTP module ($N=171$)};
\end{tikzpicture}
\caption{Flowchart of participant inclusion.}
\label{fig:flow}
\end{figure}
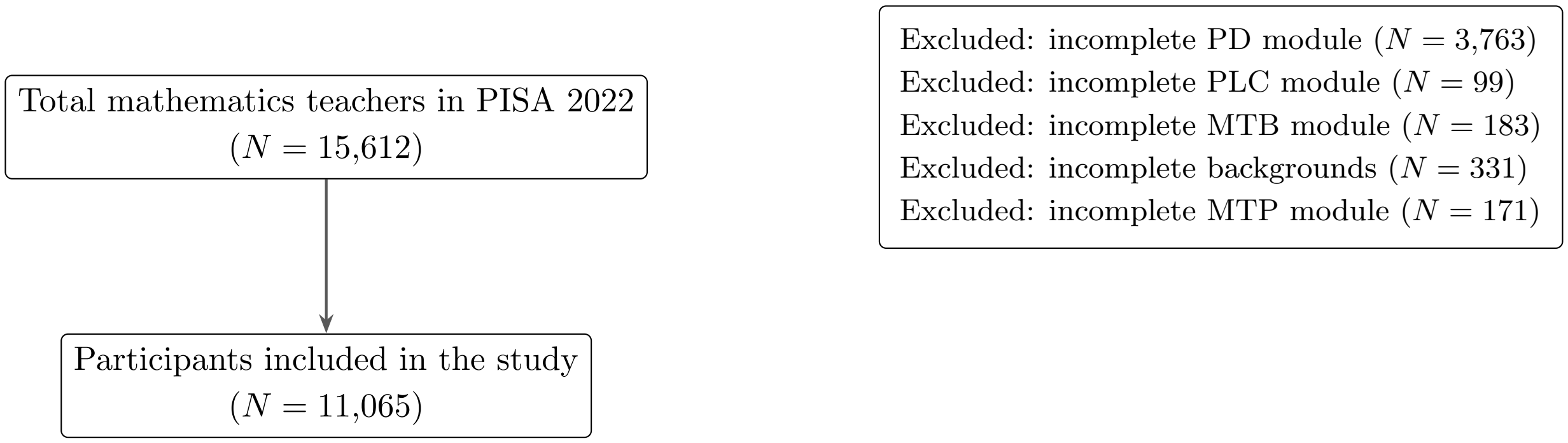

\subsection{Instruments}

\paragraph{Professional development (PD).}
PD is a latent construct measured by four items from the PISA 2022 TC150 module (Table~\ref{tab:items-pd}). Teachers rated the extent to which each topic was part of their formal education or training on a three-point scale: not at all, overview or introduction, or an area of emphasis.

\begin{table}[h]
\centering
\caption{Professional development items.}
\label{tab:items-pd}
\begin{tabular}{lp{0.72\textwidth}}
\toprule
Code & Description \\
\midrule
PD01 & Pedagogy / teaching mathematics \\
PD02 & Remedial mathematics \\
PD03 & Special education \\
PD04 & Assessment methods in mathematics \\
\bottomrule
\end{tabular}
\end{table}

\paragraph{Professional learning community (PLC).}
PLC is a latent mediator measured by four TC046 items (Table~\ref{tab:items-plc}). Teachers reported the frequency of collegial activities on a six-point scale: never, once a year, 2--4 times a year, 5--10 times a year, 1--3 times a month, or once a week or more.

\begin{table}[h]
\centering
\caption{Professional learning community items.}
\label{tab:items-plc}
\begin{tabular}{lp{0.72\textwidth}}
\toprule
Code & Description \\
\midrule
PLC01 & Exchange teaching materials with colleagues \\
PLC02 & Discuss the learning development of specific students \\
PLC03 & Work with other teachers to ensure common standards in evaluations \\
PLC04 & Attend team conferences \\
\bottomrule
\end{tabular}
\end{table}

\paragraph{Mathematics teaching belief (MTB).}
MTB is a latent mediator measured by five TC230 items (Table~\ref{tab:items-mtb}). Respondents rated agreement on a four-point scale: strongly disagree, disagree, agree, strongly agree.

\begin{table}[h]
\centering
\caption{Mathematics teaching belief items.}
\label{tab:items-mtb}
\begin{tabular}{lp{0.72\textwidth}}
\toprule
Code & Description \\
\midrule
MTB01 & The goal of teaching mathematics is to help students use mathematics to solve real-world problems. \\
MTB02 & I want my students to see the structure of the number system and the logic of mathematics. \\
MTB03 & Students should be able to figure out for themselves whether they have solved a problem correctly. \\
MTB04 & An important reason for teaching mathematics is to help students become more logical. \\
MTB05 & Doing mathematics requires hypothesising, estimating, and creative thinking. \\
\bottomrule
\end{tabular}
\end{table}

\paragraph{Mathematics teaching practice (MTP).}
MTP is the latent outcome measured by nine items (Table~\ref{tab:items-mtp}). Teachers reported the frequency of instructional behaviours on a five-point scale: never or almost never, less than half the lessons, about half, more than half, or every lesson.

\begin{table}[h]
\centering
\caption{Mathematics teaching practice items.}
\label{tab:items-mtp}
\begin{tabular}{lp{0.72\textwidth}}
\toprule
Code & Description \\
\midrule
MTP01 & Ask students to think of everyday-life problems that could be solved with new mathematics knowledge. \\
MTP02 & Show students how mathematics can be useful in everyday life. \\
MTP03 & Encourage students to think mathematically. \\
MTP04 & Teach students how to use mathematical logic when approaching new situations. \\
MTP05 & Show how problems that look difficult can be solved more easily by understanding the organisation of the number system. \\
MTP06 & Give everyday-life problems involving numbers and ask students to make a decision about the situation. \\
MTP07 & Ask students how different topics are connected to a bigger mathematical idea. \\
MTP08 & Encourage students to think about how an everyday-life problem could be solved using mathematics. \\
MTP09 & Explain how different mathematical ideas connect to a larger context. \\
\bottomrule
\end{tabular}
\end{table}

\subsection{Analytical approach}

The analysis used partial least squares structural equation modelling (PLS-SEM) in SmartPLS 4. PLS-SEM is suited to models with multiple indicators and complex structural relationships, and it allows separate evaluation of the measurement and structural models \citep{Hair2019,Hair2022,Henseler2014}. Reflective measurement models were assessed through indicator loadings, internal consistency (Cronbach's $\alpha$ and composite reliability, CR), convergent validity (average variance extracted, AVE), and discriminant validity. The structural model was estimated with 5{,}000 bootstrap resamples to obtain path coefficients, confidence intervals, and indirect effects.

The model is confirmatory: it tests a pre-specified set of relationships derived from the literature. Because the data are cross-sectional, the analysis cannot establish causal direction, and alternative model specifications remain possible.

\section{Results}

\subsection{Measurement model}

\begin{figure}[ht]
\centering
\includegraphics[width=0.9\textwidth]{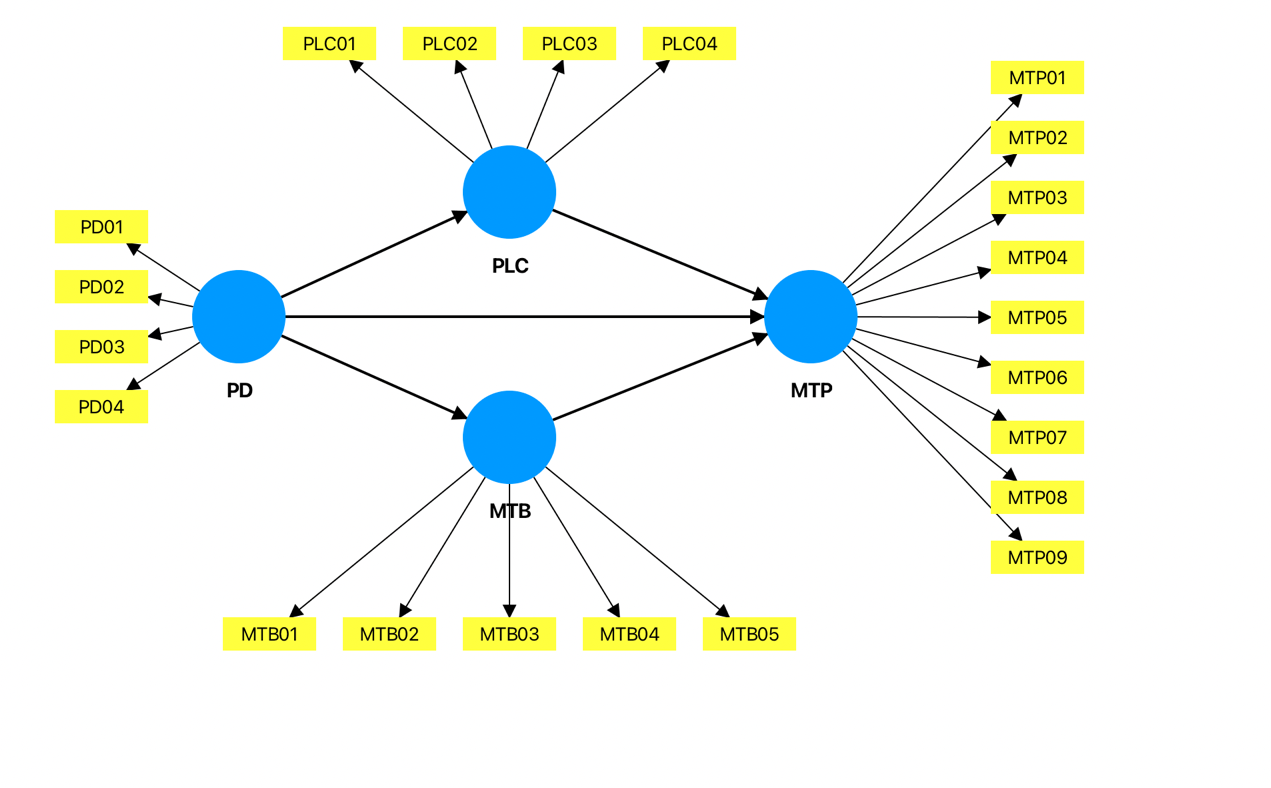}
\caption{Measurement model estimated using the consistent PLS algorithm. PD = professional development; PLC = professional learning community; MTB = mathematics teaching belief; MTP = mathematics teaching practice.}
\label{fig:measurement}
\end{figure}

Table~\ref{tab:reliability} reports loadings, reliability, and convergent validity. PD showed $\alpha=0.698$, CR $=0.740$, and AVE $=0.528$; PLC showed $\alpha=0.793$, CR $=0.825$, and AVE $=0.615$; MTB showed $\alpha=0.756$, CR $=0.762$, and AVE $=0.504$; MTP showed $\alpha=0.937$, CR $=0.938$, and AVE $=0.666$. The PD Cronbach's $\alpha$ sits slightly below the conventional 0.70 threshold but remains within an acceptable range, and its AVE exceeds 0.50. Figure~\ref{fig:measurement} shows the reflective measurement model estimated with the consistent PLS algorithm.

\begin{table}[h]
\centering
\caption{Reliability, validity, and indicator loadings.}
\label{tab:reliability}
\begin{tabular}{lcccccc}
\toprule
Construct & Item & Loading & $\alpha$ & CR & AVE & VIF \\
\midrule
PD & PD01 & 0.601 & 0.698 & 0.740 & 0.528 & 1.270 \\
 & PD02 & 0.820 & & & & 1.531 \\
 & PD03 & 0.623 & & & & 1.168 \\
 & PD04 & 0.830 & & & & 1.670 \\
PLC & PLC01 & 0.733 & 0.793 & 0.825 & 0.615 & 1.666 \\
 & PLC02 & 0.817 & & & & 1.699 \\
 & PLC03 & 0.866 & & & & 1.893 \\
 & PLC04 & 0.712 & & & & 1.351 \\
MTB & MTB01 & 0.717 & 0.756 & 0.762 & 0.504 & 1.311 \\
 & MTB02 & 0.755 & & & & 1.506 \\
 & MTB03 & 0.670 & & & & 1.356 \\
 & MTB04 & 0.696 & & & & 1.446 \\
 & MTB05 & 0.710 & & & & 1.384 \\
MTP & MTP01 & 0.775 & 0.937 & 0.938 & 0.666 & 2.388 \\
 & MTP02 & 0.820 & & & & 2.839 \\
 & MTP03 & 0.743 & & & & 2.291 \\
 & MTP04 & 0.798 & & & & 2.611 \\
 & MTP05 & 0.793 & & & & 2.330 \\
 & MTP06 & 0.852 & & & & 3.209 \\
 & MTP07 & 0.847 & & & & 3.249 \\
 & MTP08 & 0.866 & & & & 3.497 \\
 & MTP09 & 0.844 & & & & 3.126 \\
\bottomrule
\end{tabular}
\end{table}

Discriminant validity was examined against the Fornell--Larcker criterion: the square root of AVE for each construct exceeds its inter-construct correlations \citep{Fornell1981}. Table~\ref{tab:discriminant} shows the diagonal values consistently above the off-diagonal correlations, indicating that respondents could differentiate the constructs.

\begin{table}[h]
\centering
\caption{Discriminant validity (square roots of AVE on the diagonal).}
\label{tab:discriminant}
\begin{tabular}{lcccc}
\toprule
 & MTB & MTP & PD & PLC \\
\midrule
MTB & 0.710 & & & \\
MTP & 0.417 & 0.816 & & \\
PD & 0.218 & 0.337 & 0.727 & \\
PLC & 0.162 & 0.265 & 0.111 & 0.784 \\
\bottomrule
\end{tabular}
\end{table}

\subsection{Structural model}

All VIF values were below 5, indicating no serious multicollinearity among exogenous constructs \citep{Kock2015}. The explained variance was $R^2=0.270$ for MTP, $R^2=0.047$ for MTB, and $R^2=0.012$ for PLC (Table~\ref{tab:r2}). By conventional benchmarks, practices reach a moderate level of explanation, whereas beliefs and especially PLC leave most variance unexplained.

\begin{table}[h]
\centering
\caption{Coefficients of determination.}
\label{tab:r2}
\begin{tabular}{lcc}
\toprule
 & $R^2$ & Adjusted $R^2$ \\
\midrule
MTB & 0.047 & 0.047 \\
MTP & 0.270 & 0.270 \\
PLC & 0.012 & 0.012 \\
\bottomrule
\end{tabular}
\end{table}

Effect sizes ($f^2$) were small to negligible for PD on MTB (0.050), MTP (0.077), and PLC (0.012); MTB had a medium-size association with MTP (0.143), while PLC's association with MTP was smaller (0.045).

Table~\ref{tab:effects} reports direct, indirect, and total effects. MTB was directly associated with MTP ($\beta=0.334$, $t=36.928$, $p<0.001$). PD was directly associated with MTB ($\beta=0.218$), MTP ($\beta=0.244$), and PLC ($\beta=0.111$); the PD--PLC association, although significant, was weak. PLC was associated with MTP ($\beta=0.184$). Two indirect pathways were significant: PD $\rightarrow$ MTB $\rightarrow$ MTP ($\beta=0.073$, $t=18.768$, $p<0.001$) and PD $\rightarrow$ PLC $\rightarrow$ MTP ($\beta=0.020$, $t=10.100$, $p<0.001$). The total association of PD with MTP was $\beta=0.337$ ($t=40.164$, $p<0.001$).

\begin{table}[h]
\centering
\caption{Direct, indirect, and total effects.}
\label{tab:effects}
\begin{tabular}{lccccc}
\toprule
Path & $\beta$ & $|t|$ & 95\% CI & $p$ \\
\midrule
\multicolumn{5}{l}{\textit{Direct effects}} \\
MTB $\rightarrow$ MTP & 0.334 & 36.928 & [0.316, 0.351] & $<0.001$ \\
PD $\rightarrow$ MTB & 0.218 & 22.831 & [0.199, 0.236] & $<0.001$ \\
PD $\rightarrow$ MTP & 0.244 & 28.690 & [0.228, 0.261] & $<0.001$ \\
PD $\rightarrow$ PLC & 0.111 & 11.263 & [0.092, 0.130] & $<0.001$ \\
PLC $\rightarrow$ MTP & 0.184 & 21.581 & [0.167, 0.201] & $<0.001$ \\
\multicolumn{5}{l}{\textit{Indirect effects}} \\
PD $\rightarrow$ MTB $\rightarrow$ MTP & 0.073 & 18.768 & [0.065, 0.080] & $<0.001$ \\
PD $\rightarrow$ PLC $\rightarrow$ MTP & 0.020 & 10.100 & [0.017, 0.025] & $<0.001$ \\
\multicolumn{5}{l}{\textit{Total effect}} \\
PD $\rightarrow$ MTP & 0.337 & 40.164 & -- & $<0.001$ \\
\bottomrule
\end{tabular}
\end{table}

\subsection{Hypothesis testing}

H1 is supported: PD was positively and significantly associated with MTP ($\beta=0.244$, 95\% CI [0.228, 0.261], $p<0.001$). H2 is supported: PLC was positively associated with MTP ($\beta=0.184$, 95\% CI [0.167, 0.201], $p<0.001$). H3 receives weak support: the PLC-mediated indirect path PD $\rightarrow$ PLC $\rightarrow$ MTP was significant but small ($\beta=0.020$, 95\% CI [0.017, 0.025], $p<0.001$). H4 is supported: MTB was positively associated with MTP ($\beta=0.334$, 95\% CI [0.316, 0.351], $p<0.001$). H5 is supported: the belief-mediated indirect path PD $\rightarrow$ MTB $\rightarrow$ MTP was significant ($\beta=0.073$, 95\% CI [0.065, 0.080], $p<0.001$). Both mediators thus carry partial indirect roles, and the direct PD--MTP association remains significant.

\section{Discussion}

The model indicates that PD is positively associated with teaching practices, with a direct association of $\beta=0.244$ ($p<0.001$), which answers RQ1. PLC and beliefs each carry a partial indirect role, addressing RQ2. The belief-mediated indirect path ($\beta=0.073$) is appreciably stronger than the PLC-mediated path ($\beta=0.020$), and MTB shows the larger individual association with practice ($\beta=0.334$).

The two pathways operate at different levels. The PLC pathway works through organisational support: colleagues exchange, internalise, and act on what they encounter in PD, consistent with accounts of collective learning in professional development \citep{Desimone2002,Garet2001}. The belief pathway operates at the individual cognitive level: teachers are more likely to enact practices aligned with PD when those practices resonate with their convictions and value identification, which aligns with social-cognitive and value-based accounts of instructional enactment \citep{Bandura1999,Handal2003,Vongkulluksn2018}. The stronger belief-mediated path suggests that personal meaning making may relate more directly to classroom behaviour than structural collegial arrangements, although community support still depends on sustained engagement at both individual and institutional levels.

Several qualifications keep these interpretations in check. First, the effects are statistically significant largely because the sample is large; their substantive magnitudes are modest. PD explains a small share of variance in MTB ($R^2=0.047$) and PLC ($R^2=0.012$), and PLC itself leaves almost all of its variance unexplained. Second, the data are cross-sectional, so the paths describe associations among concurrently reported constructs rather than demonstrated causal effects. Phrasing such as ``predict'' or ``impact'' in earlier readings should be understood as relational language, not causal inference. Third, the constructs are bounded by PISA's indicators: PD reflects preparation-related training coverage, the PLC items reflect collegial exchange rather than full lesson-study or CoP inquiry cycles, and practices are captured through teachers' declarations rather than observation. Any link between a particular PISA indicator and classroom behaviour should therefore be read cautiously.

The study also leaves several plausible confounders unmodelled. Teachers' pre-service training, years of experience, and mathematical knowledge for teaching are likely to relate to both beliefs and practice \citep{Ball2008}, and their omission means the estimated associations are conditional on a simplified model. Because the sample combines teachers from different educational systems, the theoretical structure was not tested for cross-system invariance; the pooled associations could mask system-specific differences in how items are understood and how the relationships operate.

\section{Limitations and future research}

Missing values were handled by listwise deletion, which may introduce selection bias; multiple imputation or full-information maximum likelihood would be more rigorous alternatives. PLS-SEM results depend on bootstrap resampling and, relative to covariance-based SEM, can be less efficient in parameter estimation for complex models, so coefficients should be read with that trade-off in mind.

The measurement of both teaching practice and beliefs rests on a limited number of items, and the practice items concentrate on real-life application, mathematical thinking, number-system understanding, and connections; other instructional orientations are not represented. This imbalance constrains how far mediation effects can be interpreted. The PLC scale likewise bundles activities of different types and goals, and its relation to PD should be examined in longitudinal rather than cross-sectional terms.

Future work should build on these gaps. Longitudinal designs would allow the sequencing of PD, beliefs, collaboration, and practice to be examined directly. Models should control for experience, pre-service training, and mathematical knowledge for teaching, and should test measurement and structural invariance across the educational systems represented in PISA. The relationship among knowledge, beliefs, PLC, practice, and PD---including the role of knowledge for teaching in Ball's sense---warrant joint investigation \citep{Ball2008}. Qualitative follow-up could also examine how teachers interpret PISA-style items and how collegial exchange translates, or fails to translate, into classroom action.

\section*{Declaration}
No artificial intelligence tools have been employed for writing, data analysis, or text revision in this work.

\section*{References}

\begingroup
\renewcommand{\refname}{}

\endgroup

\end{document}